\documentclass[12pt,reqno]{amsart}
\usepackage{amsmath, amsfonts, amssymb, amsthm, hyperref,cite,color}
\usepackage{bm}
\usepackage{booktabs}
\usepackage{array}
\usepackage{mathrsfs}
\usepackage{enumitem}
\allowdisplaybreaks[4]
\def\l{\left}
\def\r{\right}
\def\bg{\bigg}
\def\({\bg(}
\def\){\bg)}
\def\t{\text}
\def\f{\frac}

\def\e{{\rm e}}

\def\eq{\equiv}

\def\d{\mathrm{d}}

\def\Z{\mathbb Z}

\def\<{\langle}
\def\>{\rangle}
\def\1{{\bf 1}}

\theoremstyle{plain}
\newtheorem{theorem}{Theorem}[section]

\newtheorem{lemma}{Lemma}[section]
\newtheorem{corollary}{Corollary}[section]
\theoremstyle{definition}

\newtheorem*{Acks}{Acknowledgments}
\theoremstyle{remark}

\numberwithin{equation}{section}

\begin{document}

\title[$q$-Extensions of two supercongruences of Deines-Fuselier-Long-Swisher-Tu]{$q$-Extensions of two supercongruences of Deines-Fuselier-Long-Swisher-Tu}

\author[Chen Wang]{Chen Wang}
\address[Chen Wang]{Department of Applied Mathematics, Nanjing Forestry University, Nanjing 210037, People's Republic of China}
\email{cwang@smail.nju.edu.cn}

\author[Sheng-Jie Wang]{Sheng-Jie Wang}
\address[Sheng-Jie Wang]{Department of Applied Mathematics, Nanjing Forestry University, Nanjing 210037, People's Republic of China}
\email{jsw@njfu.edu.cn}

\author[He-Xia Ni]{He-Xia Ni$^{\ast}$}
\address[He-Xia Ni]{Department of Applied Mathematics, Nanjing Audit University, Nanjing 211815, People's Republic of China}
\email{nihexia@yeah.net}

\begin{abstract}
In 2016, Deines, Fuselier, Long, Swisher and Tu proved the supercongruence
$$
\sum_{k=0}^{p-1}\frac{(\frac{d-1}{d})_k^d}{k!^d}\equiv-\Gamma_p\left(\frac{1}{d}\right)^d\pmod{p^2}
$$
for any integer $d\geq 3$ and any prime $p\equiv 1\pmod{d}$, where $(x)_k$ denotes the Pochhammer symbol and $\Gamma_p$ denotes Morita's $p$-adic Gamma function. They further conjectured that this supercongruence, together with a companion supercongruence, holds modulo $p^3$. Both conjectures were subsequently confirmed by the first author and Pan in 2022. In this paper, we establish two $q$-supercongruences modulo the cube of a cyclotomic polynomial, valid for all integers $d,n\geq3$ with $n\equiv1\pmod d$. For $n=p$ prime, their limits as $q\to1$ recover the two supercongruences modulo $p^3$.
\end{abstract}

\thanks{$^{\ast}$Corresponding author}

\maketitle

\section{Introduction}
Define the truncated hypergeometric series as follows:
$$
{}_{r+1}F_r\bigg[\begin{matrix}\alpha_0&\alpha_1&\cdots&\alpha_r\\ &\beta_1&\cdots&\beta_r\end{matrix}\bigg|\,z\bigg]_m:=\sum_{k=0}^{m}\frac{(\alpha_0)_k\cdots(\alpha_r)_k}{(\beta_1)_k\cdots(\beta_r)_k}\cdot\frac{z^k}{k!},
$$
where
$$
(\alpha)_k:=\begin{cases}
\alpha(\alpha+1)\cdots(\alpha+k-1),&\text{if }k\geq 1,\\
1,&\text{if }k=0,
\end{cases}
$$
is the so-called $k$-th rising factorial of $\alpha$, or Pochhammer symbol. 

In 2003, while studying hypergeometric families of Calabi-Yau manifolds, Rodriguez-Villegas \cite{RV2003} discovered (numerically) 22 supercongruences. For example, he conjectured that for any odd prime $p$,
\begin{equation}\label{RVconj}
{}_2F_1\bigg[\begin{matrix}\f12&\f12\\ &1\end{matrix}\bigg|\ 1\bigg]_{p-1}\eq (-1)^{(p-1)/2}\pmod{p^2}.
\end{equation}
The conjecture was later confirmed by Mortenson \cite{Mortenson2003} via Gaussian hypergeometric functions over finite fields \cite{Greene1987} and the Gross-Koblitz formula \cite{GrossKoblitz1979}. By the $p$-adic analogue of Euler's reflection formula, we may rewrite the right-hand side of \eqref{RVconj} as $-\Gamma_p(\f12)^2$, where $\Gamma_p$ denotes Morita’s $p$-adic Gamma function \cite{Morita1975}. In 2016, Long and Ramakrishna \cite{LongRama2016} observed that for any prime $p\eq1\pmod3$, 
\begin{equation}\label{LongRamaObservation}
{}_3F_2\bigg[\begin{matrix}\f23&\f23&\f23\\ &1&1\end{matrix}\bigg|\ 1\bigg]_{p-1}\eq -\Gamma_p\l(\f13\r)^3\pmod{p^2}.
\end{equation}
It was later proved by Deines et al. \cite{DFLST2016}, who also established a general extension of \eqref{RVconj} and \eqref{LongRamaObservation} as follows: for $d\geq3$ and $p\eq1\pmod d$ prime,
\begin{equation}\label{DFLSTres}
_dF_{d-1}\bigg[\begin{matrix} \f{d-1}{d}&\f{d-1}{d}&\ldots&\f{d-1}{d}\\ &1&\ldots&1\end{matrix}\bigg | \, 1\bigg]_{p-1}\eq -\Gamma_p\bigg(\f{1}{d}\bigg)^d\pmod{p^2}.
\end{equation}
Deines et al. \cite[Conjecture 3]{DFLST2016} even conjectured that \eqref{DFLSTres} holds modulo $p^3$. Moreover, they \cite[Section 7.2, (4)]{DFLST2016} numerically observed the following companion supercongruence: 
\begin{equation}\label{DFLSTconj}
p^d {}_{d+1}F_{d}\bigg[\begin{matrix} 1&1&\ldots&1\\
&\f{d+1}{d}&\ldots&\f{d+1}{d}\end{matrix}\bigg | \, 1\bigg]_{p-1}
\eq-\Gamma_p\l(\f{1}{d}\r)^d\pmod{p^3}.    
\end{equation}
These two conjectures were confirmed by the first author and Pan \cite[Theorems 1.1 and 1.2]{WangPan2022} in 2022.

We first recall some standard notation for $q$-series. Let $q$ be a complex number with $|q|<1$. The $q$-integer $[n]_q$ is defined by $[n]_q:=(1-q^n)/(1-q)$. The $q$-Pochhammer symbol ($q$-shifted factorial) is defined by $(a;q)_0:=1$ and $(a;q)_n:=(1-a)(1-aq)\cdots(1-aq^{n-1})$ for $n\geq1$ or $n=\infty$. For the sake of brevity, we adopt the following simplified notation:
$$
(a_1,a_2,\ldots,a_s;q)_n=(a_1;q)_n(a_2;q)_n\cdots(a_s;q)_n.
$$
Let $\Phi_n(q)$ be the $n$-th cyclotomic polynomial in $q$, which is irreducible over the integers and can be factorized in $\mathbb{C}$ as
$$
\Phi_n(q)=\prod_{\substack{1\leq k\leq n\\ \gcd(k,n)=1}}(q-\zeta^k),
$$
where $\zeta$ is an $n$-th primitive root of unity. It is known that
$$
q^n-1=\prod_{d\mid n}\Phi_d(q).
$$

In 2023, using the so-called creative microscoping method introduced by Guo and Zudilin \cite{GuoZudilin2019}, Guo \cite{Guo2023} established a common $q$-analogue of \eqref{RVconj}--\eqref{DFLSTres}:  for integers $d, n>1$ with $n\eq1\pmod{d}$, 
\begin{equation}\label{Guo_common_qcon}
\sum_{k=0}^{n-1}\f{(q^{d-1};q^d)_k^dq^{dk}}{(q^d;q^d)_k^d}\eq \f{(q^d;q^d)_{(d-1)(n-1)/d}q^{(d-1)(n-1)(d+n-1)/(2d)}}{(q^d;q^d)_{(n-1)/d}^{d-1}(-1)^{(d-1)(n-1)/d}}\pmod{\Phi_n(q)^2}.    
\end{equation}
Here and in what follows, we take congruences in the ring of rational functions over $\Z$ whose reduced denominators are coprime to $\Phi_n(q)$. Recently, Wei and Wang \cite{WeiWang2025} provided a partial $q$-analogue of \cite[Theorem 1.1]{WangPan2022} in the case $d=3$ as follows: for integers $n>1$ with $n\eq1\pmod3$, modulo $\Phi_n(q)^3$,
\begin{equation}\label{WeiWangres}
\sum_{k=0}^{n-1}\f{(1+q^{3k+1})(q^2;q^3)_k^3}{(1+q)(q^3;q^3)_k^3}\eq q^{(2-2n)/3}[n]_{q^2}\f{(q^3;q^3)_{(2n-2)/3}}{(q^4;q^3)_{(2n-2)/3}}\l\{1-4[n]_q^2\sum_{j=1}^{(n-1)/3}\f{q^{3j}}{[3j]_q^2}\r\}.
\end{equation}
Guo \cite{Guo2025} presented partial $q$-analogues of \cite[Theorem 1.1]{WangPan2022} in the cases $d=4,5$. For example, he proved that for integers $n>1$ with $n\eq1\pmod4$, modulo $\Phi_n(q)^3$,
\begin{align}\label{Guores}
\sum_{k=0}^{n-1}\f{(1+q^{8k+3})(q^6;q^8)_k^4}{(1+q^3)(q^8;q^8)_k^4}&\eq q^{(9-9n)/2}\f{(q^{12},q^{14};q^8)_{(3n-3)/4}}{(q^6,q^8;q^8)_{(3n-3)/4}}\l\{1-6[n]_q^2\sum_{j=1}^{(3n-3)/4}\f{q^{8j}}{[8j]_q^2}\r\}\notag\\
&\quad\times \sum_{k=0}^{(3n-3)/4}\f{(q^4,q^6,q^6,q^6;q^8)_k}{(q^7,q^8,q^{11},q^{12};q^8)_k}q^{8k}.
\end{align}
Similarly, the third author and Kang \cite{NiKang2026} gave an incomplete $q$-analogue of \cite[Theorem 1.1]{WangPan2022}. The right-hand side of \eqref{Guores} still contains a truncated basic hypergeometric sum. Our aim is to obtain an expression involving finite products and an explicit harmonic correction for every $d\geq3$.

The first objective of this paper is to establish a complete $q$-analogue of \cite[Theorem 1.1]{WangPan2022}.

\begin{theorem}\label{mainth1}
Let $d,n\geq3$ be integers with $n\eq1\pmod{d}$. Put $m=(n-1)/d,\ M=n-1-m$ and $Q=q^d$. Then, modulo $\Phi_n(q)^3$,
\begin{align}\label{mainth1eq}
&\sum_{k=0}^{n-1}(Q^k+q^{(d-1)(n^2-1)/2})\f{(Q/q;Q)_k^d}{(Q;Q)_k^d}\notag\\
&\qquad\eq (-1)^{M}Q^{(d-1)m(m+1)/2}\f{(Q;Q)_{M}}{(Q;Q)_m^{d-1}}\notag\\
&\qquad\quad\times\l\{2-d(d-1)[n]_q^2\sum_{j=1}^{m}\f{q^{dj}}{[dj]_q^2}-\f{d(d-1)(n^2-1)(1-q^n)^2}{24}\r\}.    
\end{align}
\end{theorem}

Let $n=p$ be a prime and take $q\to1$ in \eqref{mainth1eq}. After cancellation, all denominators occurring in the specialization at $q=1$ are $p$-adic units. Thus we obtain the following supercongruence.

\begin{corollary}\label{cor1}
Let $d\geq3$ be an integer and $p$ a prime with $p\eq1\pmod{d}$. Put $m=(p-1)/d$. Then
\begin{equation}\label{Cor1eq}
{}_dF_{d-1}\bigg[\begin{matrix} \f{d-1}{d}&\f{d-1}{d}&\ldots&\f{d-1}{d}\\ &1&\ldots&1\end{matrix}\bigg | \, 1\bigg]_{p-1}\eq (-1)^{m}\f{(p-1-m)!}{m!^{d-1}}\l(1-\f{d-1}{2d}p^2H_m^{(2)}\r)\pmod{p^3},
\end{equation}
where $H_m^{(2)}:=\sum_{j=1}^m1/j^2$ is the $m$-th harmonic number of order $2$.
\end{corollary}

In view of \cite[(3.4)]{WangPan2022},
\begin{equation}\label{WangPanStep1}
(-1)^{m}\f{(p-1-m)!}{m!^{d-1}}\eq-\Gamma_p\l(\f1d\r)^d\l(1+\f{d-1}{2d}p^2\l(G_2\l(\f1d\r)-G_1\l(\f1d\r)^2\r)\r)\pmod{p^3},
\end{equation}
where $G_1(x)=\Gamma_p'(x)/\Gamma_p(x)$ and $G_2(x)=\Gamma_p''(x)/\Gamma_p(x)$. Meanwhile, from the proof of \cite[Lemma 2.6]{WangPan2022}, we know
\begin{equation}\label{WangPanStep2}
G_2\l(\f1d\r)-G_1\l(\f1d\r)^2\eq H_m^{(2)}\pmod{p}. 
\end{equation}
Substituting \eqref{WangPanStep1} and \eqref{WangPanStep2} into \eqref{Cor1eq}, we immediately obtain
$$
_dF_{d-1}\bigg[\begin{matrix} \f{d-1}{d}&\f{d-1}{d}&\ldots&\f{d-1}{d}\\ &1&\ldots&1\end{matrix}\bigg | \, 1\bigg]_{p-1}\eq -\Gamma_p\bigg(\f{1}{d}\bigg)^d\pmod{p^3}.
$$
Therefore, Theorem \ref{mainth1} is indeed a $q$-analogue of \cite[Theorem 1.1]{WangPan2022}.

We also establish a $q$-analogue of \eqref{DFLSTconj}.

\begin{theorem}\label{mainth2}
Under the assumptions and with the notations of Theorem \ref{mainth1},  modulo $\Phi_n(q)^3$,
\begin{align}\label{mainth2eq}
&[n]_q^d\sum_{k=0}^{n-1}(1+q^{(d-1)(n^2-1)/2-d(n-1)}Q^k)\f{(Q;Q)_k^d}{(qQ;Q)_k^d}\notag\\
&\qquad\eq (-1)^{M}Q^{(d-1)m(m+1)/2}\f{(Q;Q)_{M}}{(Q;Q)_m^{d-1}}\notag\\
&\qquad\quad\times\l\{2-d(d-1)[n]_q^2\sum_{j=1}^{m}\f{q^{dj}}{[dj]_q^2}+\f{d(n-1)(5dn-7d-n-1)(1-q^n)^2}{24}\r\}.
\end{align}
\end{theorem}

Letting $n=p$ be a prime, taking $q\to1$ in \eqref{mainth2eq} and via similar arguments as in \eqref{WangPanStep1} and \eqref{WangPanStep2}, we obtain the following supercongruence, which means that Theorem \ref{mainth2} is indeed a $q$-analogue of \eqref{DFLSTconj}.

\begin{corollary}\label{cor2}
Under the assumptions and with the notations of Corollary \ref{cor1}, we have
\begin{equation}\label{Cor2eq}
p^d {}_{d+1}F_{d}\bigg[\begin{matrix} 1&1&\ldots&1\\
&\f{d+1}{d}&\ldots&\f{d+1}{d}\end{matrix}\bigg | \, 1\bigg]_{p-1}
\eq -\Gamma_p\bigg(\f{1}{d}\bigg)^d\pmod{p^3}.
\end{equation}
\end{corollary}

We shall prove Theorems \ref{mainth1} and \ref{mainth2} in Sections \ref{sec2} and \ref{sec3}, respectively. To prove Theorem \ref{mainth1}, we make use of a terminating $q$-Karlsson–Minton summation due to Gasper (cf. \cite[(1.9.9)]{GasperRahman2004}). An expansion in $q^n-1$ shows that the linear terms cancel. We evaluate the quadratic correction by combining the expansions at $q$ and $q^{-1}$ and using identities obtained by differentiating the summation formula with respect to its parameters. Note that the right-hand sides of \eqref{mainth1eq} and \eqref{mainth2eq} have the same product factor
and the same $q$-harmonic correction. This suggests deriving \eqref{mainth2eq}
from \eqref{mainth1eq} by computing the difference of their left-hand sides. The key to the proof of Theorem \ref{mainth2} is Lemma \ref{zeta_to_cyclotomic}, which enables us to reduce the proof of congruences modulo powers of the cyclotomic polynomial $\Phi_n(q)$ to that of certain identities involving primitive $n$-th roots of unity. More precisely, by setting $q=\zeta \e^{-x}$, where $\zeta$ is a primitive $n$-th root of unity, we can establish the desired congruence modulo $\Phi_n(q)^3$ by comparing the Taylor expansions of both sides at $x=0$ up to the quadratic term.

\section{Proof of Theorem \ref{mainth1}}\label{sec2}
We need the following terminating form of the $q$-Karlsson-Minton summation due to Gasper (cf. \cite[(1.9.9)]{GasperRahman2004}).

\begin{lemma}\label{q-Karlsson-Minton}
For nonnegative integers $n_1,\ldots,n_r$,
\begin{equation}\label{q-Karlsson-Minton-id}
\sum_{k=0}^N\f{(q^{-N},b_1q^{n_1},\ldots,b_rq^{n_r};q)_k}{(q,b_1,\ldots,b_r;q)_k}q^k=(-1)^Nq^{\binom{n_1}{2}+\cdots+\binom{n_r}{2}}\f{(q;q)_Nb_1^{n_1}\cdots b_r^{n_r}}{(b_1;q)_{n_1}\cdots(b_r;q)_{n_r}},
\end{equation}
where $N=n_1+\cdots+n_r$. 
\end{lemma}

The following result concerns an expansion of $\sum_{k=0}^{n-1}Q^k(Q/q;Q)_k^d/(Q;Q)_k^d$ in powers of $q^n-1$.

\begin{lemma}\label{th1sumQ}
Under the assumptions of Theorem \ref{mainth1}, modulo $\Phi_n(q)^3$, one has
\begin{align}\label{th1sumQ-eq}
\sum_{k=0}^{n-1}Q^k\f{(Q/q;Q)_k^d}{(Q;Q)_k^d}&\eq (-1)^{M}Q^{(d-1)m(m+1)/2}\f{(Q;Q)_{M}}{(Q;Q)_m^{d-1}}\notag\\
&\quad+\f{d(d-1)(1-q^n)^2}{2}\sum_{k=0}^{M}Q^k\f{(Q/q;Q)_k^d}{(Q;Q)_k^d}\sum_{j=0}^{k-1}\f{q^{d-1+dj}}{(1-q^{d-1+dj})^2}.
\end{align}
\end{lemma}

\begin{proof}
For $k\geq M+1$, the factor $(Q/q;Q)_k$ contains
\[
1-q^{d-1+dM}=1-q^{(d-1)n},
\]
which is divisible by $\Phi_n(q)$, while the denominator $(Q;Q)_k^d$ is coprime to $\Phi_n(q)$. Hence
\begin{equation}\label{eq:first-tail}
\sum_{k=0}^{n-1}Q^k\f{(Q/q;Q)_k^d}{(Q;Q)_k^d}\equiv\sum_{k=0}^{M}Q^k\f{(Q/q;Q)_k^d}{(Q;Q)_k^d}
\pmod{\Phi_n(q)^3}.
\end{equation}
Taking $r=d-1,\ n_1=\cdots=n_{d-1}=m$ and $q=b_1=\cdots=b_{d-1}=Q$ in Lemma \ref{q-Karlsson-Minton} gives
\begin{equation}\label{subs}
\sum_{k=0}^{M}Q^k\frac{(Q^{-M};Q)_k(Q^{m+1};Q)_k^{d-1}}
{(Q;Q)_k^d}=(-1)^{M}Q^{(d-1)m(m+1)/2}\f{(Q;Q)_{M}}{(Q;Q)_m^{d-1}}.
\end{equation}

Put $y=q^n$ and $x_j=q^{d-1+dj}$. Since
\[
Q^{-M}=q^{d-1}y^{-(d-1)},
\qquad
Q^{m+1}=q^{d-1}y,
\]
one has
\begin{equation}\label{quotientdiff}
\frac{(Q^{-M};Q)_k(Q^{m+1};Q)_k^{d-1}}
{(Q;Q)_k^d}
=\f{(Q/q;Q)_k^d}{(Q;Q)_k^d}\prod_{j=0}^{k-1}
\frac{f_j(y)}
     {(1-x_j)^d},
\end{equation}
where $f_j(y):=(1-x_jy^{-(d-1)})(1-x_jy)^{d-1}$. It is easy to check that 
$$
f_j'(1)=0\quad \t{and}\quad f_j''(1)=-d(d-1)x_j(1-x_j)^{d-2}.
$$
Then we further obtain
\begin{align*}
\f{\d}{\d y}\l(\prod_{j=0}^{k-1}f_j(y)\r)\bigg|_{y=1}&=\prod_{j=0}^{k-1}f_j(1)\sum_{j=0}^{k-1}\f{f_j'(1)}{f_j(1)}=0,\\
\f{\d^2}{\d y^2}\l(\prod_{j=0}^{k-1}f_j(y)\r)\bigg|_{y=1}&=\prod_{j=0}^{k-1}f_j(1)\l(\sum_{j=0}^{k-1}\f{f_j'(1)}{f_j(1)}\r)^2+\prod_{j=0}^{k-1}f_j(1)\sum_{j=0}^{k-1}\f{f_j''(1)f_j(1)-f_j'^2(1)}{f_j^2(1)}\\
&=\prod_{j=0}^{k-1}f_j(1)\sum_{j=0}^{k-1}\f{f_j''(1)}{f_j(1)}\\
&=-d(d-1)\prod_{j=0}^{k-1}(1-x_j)^d\sum_{j=0}^{k-1}\f{x_j}{(1-x_j)^2}.
\end{align*}
Therefore, we have the following Taylor expansion:
$$
\prod_{j=0}^{k-1}\frac{f_j(y)}{(1-x_j)^d}=1-\f{d(d-1)}{2}\sum_{j=0}^{k-1}\f{x_j}{(1-x_j)^2}(y-1)^2+O((y-1)^3).
$$
Note that for $0\le j<M$, each $1-x_j$ in the denominator of \eqref{quotientdiff} is a unit modulo $\Phi_n(q)$. Combining the above and substituting $y=q^n$ and $x_j=q^{d-1+dj}$ into \eqref{quotientdiff}, we deduce that
\begin{align*}
&\frac{(Q^{-M};Q)_k(Q^{m+1};Q)_k^{d-1}}
{(Q;Q)_k^d}\\
&\qquad\eq\f{(Q/q;Q)_k^d}{(Q;Q)_k^d}\l\{1-\f{d(d-1)(1-q^n)^2}{2}\sum_{j=0}^{k-1}\f{q^{d-1+dj}}{(1-q^{d-1+dj})^2}\r\}\pmod{\Phi_n(q)^3}.
\end{align*}
Substituting this into \eqref{subs} proves \eqref{th1sumQ-eq}.
\end{proof}

\begin{lemma}\label{th1sumQ-rewrite}
Under the assumptions of Theorem \ref{mainth1}, modulo $\Phi_n(q)^3$, one has
\begin{align}\label{th1sumQ-rewrite-eq}
&\sum_{k=0}^{n-1}q^{(d-1)(n^2-1)/2}\f{(Q/q;Q)_k^d}{(Q;Q)_k^d}\eq (-1)^{M}Q^{(d-1)m(m+1)/2}\f{(Q;Q)_{M}}{(Q;Q)_m^{d-1}}\notag\\
&\qquad\qquad+\f{d(d-1)(1-q^n)^2}{2}\sum_{k=0}^{M}q^{(d-1)(n^2-1)/2}\f{(Q/q;Q)_k^d}{(Q;Q)_k^d}\sum_{j=0}^{k-1}\f{q^{d-1+dj}}{(1-q^{d-1+dj})^2}.
\end{align}
\end{lemma}

\begin{proof}
Since all basic hypergeometric sums used before terminate, we regard
their summation formulas as identities of rational functions in $q$.
Moreover, $\Phi_n(q^{-1})=q^{-\varphi(n)}\Phi_n(q)$, so the
substitution $q\mapsto q^{-1}$ preserves congruences modulo powers
of $\Phi_n(q)$ in the ring of rational functions over $\Z$ whose reduced denominators are coprime to $\Phi_n(q)$. Therefore, letting $q\mapsto q^{-1}$ in \eqref{th1sumQ-eq}, modulo $\Phi_n(q)^3$, one has
\begin{align}\label{qtoq-1}
\sum_{k=0}^{n-1}Q^{-k}\f{(q/Q;Q^{-1})_k^d}{(Q^{-1};Q^{-1})_k^d}&\eq (-1)^{M}Q^{-(d-1)m(m+1)/2}\f{(Q^{-1};Q^{-1})_{M}}{(Q^{-1};Q^{-1})_m^{d-1}}\notag\\
&\quad+\f{d(d-1)(1-q^{-n})^2}{2}\sum_{k=0}^{M}Q^{-k}\f{(q/Q;Q^{-1})_k^d}{(Q^{-1};Q^{-1})_k^d}\sum_{j=0}^{k-1}\f{q^{-(d-1+dj)}}{(1-q^{-(d-1+dj)})^2}.
\end{align}
Note that $(a;Q^{-1})_k=(-1)^ka^k/Q^{k(k-1)/2}(a^{-1};Q)_k$. Applying this to \eqref{qtoq-1}, we have
\begin{align*}
\sum_{k=0}^{n-1}\f{(Q/q;Q)_k^d}{(Q;Q)_k^d}&\eq (-1)^{M}q^{d(d-1)m(m+1)/2-(d-1)(n^2-1)/2}\f{(Q;Q)_{M}}{(Q;Q)_m^{d-1}}\\
&\quad+\f{d(d-1)(1-q^{n})^2}{2}\sum_{k=0}^{M}\f{(Q/q;Q)_k^d}{(Q;Q)_k^d}\sum_{j=0}^{k-1}\f{q^{d-1+dj}}{(1-q^{d-1+dj})^2}\pmod{\Phi_n(q)^3},
\end{align*}
where we have used $q^{2n}\eq1\pmod{\Phi_n(q)}$. Then, multiplying both sides by $q^{(d-1)(n^2-1)/2}$, we conclude the proof.
\end{proof}

For any nonnegative integer $s$ define the following $q$-harmonic numbers:
$$
H_s(q):=\sum_{k=1}^s\f{q^k}{1-q^k}\quad \t{and}\quad H_s^{(2)}(q):=\sum_{k=1}^s\f{q^k}{(1-q^k)^2}.
$$
We now consider several sums involving $q$-harmonic numbers at any primitive $n$-th root of unity $\zeta$.

\begin{lemma}\label{harmonicsym} 
For any positive integer $n$, we have
\begin{align}
\label{harmonic1}H_{n-1}(\zeta)&=-\f{n-1}{2},\\
\label{harmonic2}H_{n-1}^{(2)}(\zeta)&=-\f{n^2-1}{12}.
\end{align}
\end{lemma}

These congruences were recorded by Bachmann-Takeyama-Tasaka \cite[(2.4)]{BTT2018}. Actually, \eqref{harmonic1} was first given by Pan \cite{Pan2008}. For the case where $n=p$ is prime, we refer the reader to \cite{Andrews1999,ShiPan2007}.

\begin{lemma}\label{sumharmonic1}
Under the assumptions of Theorem \ref{mainth1}, we have
\begin{gather}
\label{sumnoharmonic}\sum_{k=0}^{M}\zeta^k\f{(\zeta^{-M};\zeta)_k^d}{(\zeta;\zeta)_k^d}=(-1)^{M}\zeta^{(d-1)m(m+1)/2}\f{(\zeta;\zeta)_{M}}{(\zeta;\zeta)_m^{d-1}},\\
\label{sumharmonic}\sum_{k=0}^{M}\zeta^k\f{(\zeta^{-M};\zeta)_k^d}{(\zeta;\zeta)_k^d}(H_{m+k}^{(2)}(\zeta)-H_{k}^{(2)}(\zeta))=0.
\end{gather}
\end{lemma}

\begin{proof}
Note that $\zeta^{-M}=\zeta^{m+1}$. Therefore, by \eqref{subs}, we immediately obtain \eqref{sumnoharmonic}.

In Lemma \ref{q-Karlsson-Minton}, taking $r=d-1,\ n_1=\cdots=n_{d-1}=m$, $b_1=\zeta \e^{-x}$, $b_2=\zeta \e^{-y}$ and $q=b_3=\cdots=b_{d-1}=\zeta$, we obtain
\begin{align}\label{subszeta}
&\sum_{k=0}^{M} \zeta^k\frac{(\zeta^{-M};\zeta)_k(\zeta^{m+1};\zeta)_k^{d-3}(\zeta^{m+1}\e^{-x};\zeta)_k(\zeta^{m+1}\e^{-y};\zeta)_k}{(\zeta;\zeta)_k^{d-2}(\zeta\e^{-x};\zeta)_k(\zeta\e^{-y};\zeta)_k}\notag\\
&\qquad=(-1)^{M}(\zeta;\zeta)_{M}\zeta^{\binom{m}{2}(d-1)}\f{(\zeta\e^{-x})^m(\zeta\e^{-y})^m}{(\zeta\e^{-x};\zeta)_m(\zeta\e^{-y};\zeta)_m}\prod_{i=3}^{d-1}\f{\zeta^m}{(\zeta;\zeta)_m}.
\end{align}
Note that 
\begin{align*}
\f{(\zeta^{m+1}\e^{-t};\zeta)_k}{(\zeta\e^{-t};\zeta)_k}\f{(\zeta\e^{-t};\zeta)_m}{(\zeta\e^{-t})^m}&=\f{(\zeta^{k+1}\e^{-t};\zeta)_m}{(\zeta\e^{-t};\zeta)_m}\f{(\zeta\e^{-t};\zeta)_m}{(\zeta\e^{-t})^m}=\zeta^{-m}\prod_{j=k+1}^{k+m}(\e^t-\zeta^j).
\end{align*}
Therefore, \eqref{subszeta} implies that
\begin{equation}\label{subszeta'}
\sum_{k=0}^{M}\zeta^k\f{(\zeta^{-M};\zeta)_k^d}{(\zeta;\zeta)_k^d}g_k(x)g_k(y)=(-1)^{M}\zeta^{(d-1)m(m+1)/2}\f{(\zeta;\zeta)_{M}}{(\zeta;\zeta)_m^{d-1}},
\end{equation}
where
$$g_k(t):=\prod_{j=k+1}^{k+m}\frac{\e^t-\zeta^j}{1-\zeta^j}.$$

It is easy to see that $g_k(0)=1$,
\[
 \frac{g_k'(t)}{g_k(t)}
   =\sum_{j=k+1}^{k+m}\frac{\e^t}{\e^t-\zeta^j},\qquad
 \left(\frac{g_k'(t)}{g_k(t)}\right)'
   =-\sum_{j=k+1}^{k+m}\frac{\e^t\zeta^j}{(\e^t-\zeta^j)^2}.
\]
Thus we find
\begin{equation}\label{deriv-id}
g_k'(0)=m+H_{m+k}(\zeta)-H_k(\zeta)\quad\t{and}\quad
 g_k''(0)-g_k'(0)^2=-H_{m+k}^{(2)}(\zeta)+H_k^{(2)}(\zeta).   
\end{equation}
Since the right-hand side of \eqref{subszeta'} is independent of $x$ and $y$, we have
\begin{equation}\label{deriv-xx}
0=\f{\partial^2}{\partial x^2}\l(\sum_{k=0}^{M}\zeta^k\f{(\zeta^{-M};\zeta)_k^d}{(\zeta;\zeta)_k^d}g_k(x)g_k(y)\r)\bigg|_{(x,y)=(0,0)}=\sum_{k=0}^{M}\zeta^k\f{(\zeta^{-M};\zeta)_k^d}{(\zeta;\zeta)_k^d}g''_k(0)    
\end{equation}
and
\begin{equation}\label{deriv-xy}
0=\f{\partial^2}{\partial x\partial y}\l(\sum_{k=0}^{M}\zeta^k\f{(\zeta^{-M};\zeta)_k^d}{(\zeta;\zeta)_k^d}g_k(x)g_k(y)\r)\bigg|_{(x,y)=(0,0)}=\sum_{k=0}^{M}\zeta^k\f{(\zeta^{-M};\zeta)_k^d}{(\zeta;\zeta)_k^d}g'_k(0)^2.    
\end{equation}
Taking the difference of \eqref{deriv-xx} and \eqref{deriv-xy}, and in view of \eqref{deriv-id}, we get the desired result.
\end{proof}

\begin{lemma}\label{eval-harmonic}
Under the assumptions of Theorem \ref{mainth1}, for $0\leq k\leq M$, we have
\begin{equation}\label{reverse-prod-eq}
q^{(d-1)(n^2-1)/2}\f{(Q/q;Q)_{M-k}^d}{(Q;Q)_{M-k}^d}\eq Q^k\f{(Q/q;Q)_k^d}{(Q;Q)_k^d}\pmod{\Phi_n(q)}.
\end{equation}
Consequently, modulo $\Phi_n(q)$, we have
\begin{equation}\label{eval-harmonic-eq}
\sum_{k=0}^{M}q^{(d-1)(n^2-1)/2}\f{(Q/q;Q)_k^d}{(Q;Q)_k^d}\sum_{j=0}^{k-1}\f{q^{d-1+dj}}{(1-q^{d-1+dj})^2}\eq\sum_{k=0}^{M}Q^k\f{(Q/q;Q)_k^d}{(Q;Q)_k^d}\sum_{j=0}^{M-k-1}\f{q^{d-1+dj}}{(1-q^{d-1+dj})^2}.
\end{equation}
\end{lemma}

\begin{proof}
It is easy to see that $Q^{-M}=q^{n-1+d(1-n)}\eq q^{d-1}\pmod{\Phi_n(q)}$. Therefore,
\begin{align*}
\f{(Q/q;Q)_{k}}{(Q;Q)_{k}}&\eq \f{(Q^{-M};Q)_{k}}{(Q;Q)_{k}}\\
&=(-1)^kQ^{-Mk+\binom{k}{2}}\frac{(Q;Q)_{M}}{(Q;Q)_k(Q;Q)_{M-k}}\pmod{\Phi_n(q)}.
\end{align*}
It follows that
\begin{align*}
\f{(Q/q;Q)_{M-k}}{(Q;Q)_{M-k}}&\eq(-1)^{M-k}Q^{-M(M-k)+\binom{M-k}{2}}\frac{(Q;Q)_{M}}{(Q;Q)_k(Q;Q)_{M-k}}\\
&\eq (-1)^MQ^{-M(M-2k)+\binom{M-k}{2}-\binom{k}{2}}\f{(Q/q;Q)_{k}}{(Q;Q)_{k}}\\
&=(-1)^MQ^{-M(M+1)/2+(M+1)k}\f{(Q/q;Q)_{k}}{(Q;Q)_{k}}\pmod{\Phi_n(q)}.
\end{align*}
Noting that $Md=md(d-1)\eq0\pmod2$ and 
\begin{align*}
q^{(d-1)(n^2-1)/2}Q^{-M(M+1)d/2+(M+1)kd}Q^{-k}&=q^{(d-1)(n^2-1)/2-M(M+1)d^2/2}Q^{(d-1)nk}\\
&=q^{-n(n-1)(d-1)(d-2)/2}Q^{(d-1)nk}\\
&\eq1\pmod{\Phi_n(q)},
\end{align*}
we obtain \eqref{reverse-prod-eq}.

By \eqref{reverse-prod-eq}, we have
\begin{align*}
&\sum_{k=0}^{M}q^{(d-1)(n^2-1)/2}\f{(Q/q;Q)_k^d}{(Q;Q)_k^d}\sum_{j=0}^{k-1}\f{q^{d-1+dj}}{(1-q^{d-1+dj})^2}\\
&\qquad=\sum_{k=0}^{M}q^{(d-1)(n^2-1)/2}\f{(Q/q;Q)_{M-k}^d}{(Q;Q)_{M-k}^d}\sum_{j=0}^{M-k-1}\f{q^{d-1+dj}}{(1-q^{d-1+dj})^2}\\
&\qquad\eq \sum_{k=0}^{M}Q^k\f{(Q/q;Q)_k^d}{(Q;Q)_k^d}\sum_{j=0}^{M-k-1}\f{q^{d-1+dj}}{(1-q^{d-1+dj})^2}\pmod{\Phi_n(q)},
\end{align*}
as required.
\end{proof}

\medskip

\noindent{\it Proof of Theorem \ref{mainth1}}. Note that $q^{d-1+dj}\eq q^{(m+j+1)d}=Q^{m+j+1}\pmod{\Phi_n(q)}$. Therefore,
\begin{align*}
\sum_{k=0}^{M}Q^k\f{(Q/q;Q)_k^d}{(Q;Q)_k^d}\sum_{j=0}^{k-1}\f{q^{d-1+dj}}{(1-q^{d-1+dj})^2}&\eq \sum_{k=0}^{M}Q^k\f{(Q/q;Q)_k^d}{(Q;Q)_k^d}\sum_{j=0}^{k-1}\f{Q^{m+j+1}}{(1-Q^{m+j+1})^2}\\
&=\sum_{k=0}^{M}Q^k\f{(Q/q;Q)_k^d}{(Q;Q)_k^d}(H_{m+k}^{(2)}(Q)-H_{m}^{(2)}(Q))\pmod{\Phi_n(q)}.
\end{align*}
Also, by Lemma \ref{eval-harmonic}, modulo $\Phi_n(q)$, we have
\begin{align*}
\sum_{k=0}^{M}q^{(d-1)(n^2-1)/2}\f{(Q/q;Q)_k^d}{(Q;Q)_k^d}\sum_{j=0}^{k-1}\f{q^{d-1+dj}}{(1-q^{d-1+dj})^2}\eq\sum_{k=0}^{M}Q^k\f{(Q/q;Q)_k^d}{(Q;Q)_k^d}(H_{M+m-k}^{(2)}(Q)-H_{m}^{(2)}(Q)).
\end{align*}
Moreover, 
$$
H_{M+m-k}^{(2)}(Q)=\sum_{j=1}^{n-1-k}\f{Q^j}{(1-Q^j)^2}=\sum_{j=k+1}^{n-1}\f{Q^{n-j}}{(1-Q^{n-j})^2}\eq H_{n-1}^{(2)}(Q)-H_{k}^{(2)}(Q)\pmod{\Phi_n(q)}.
$$
Combining the above, we deduce that
\begin{align}\label{mainth1key}
&\sum_{k=0}^{M}(Q^k+q^{(d-1)(n^2-1)/2})\f{(Q/q;Q)_k^d}{(Q;Q)_k^d}\sum_{j=0}^{k-1}\f{q^{d-1+dj}}{(1-q^{d-1+dj})^2}\notag\\
&\qquad\eq \sum_{k=0}^{M}Q^k\f{(Q/q;Q)_k^d}{(Q;Q)_k^d}(H_{n-1}^{(2)}(Q)+H_{m+k}^{(2)}(Q)-H_k^{(2)}(Q)-2H_{m}^{(2)}(Q))\pmod{\Phi_n(q)}.
\end{align}

Since $d\geq3$ and $d\mid (n-1)$, we have $\gcd(n,d)=1$. Thus, for any $n$-th primitive root of unity $\zeta$, $\zeta^d$ is also primitive. By \eqref{mainth1key}, Lemmas \ref{harmonicsym} and \ref{sumharmonic1}, we have
\begin{align*}
&\sum_{k=0}^{M}(Q^k+q^{(d-1)(n^2-1)/2})\f{(Q/q;Q)_k^d}{(Q;Q)_k^d}\sum_{j=0}^{k-1}\f{q^{d-1+dj}}{(1-q^{d-1+dj})^2}\\
&\qquad\eq -(-1)^{M}Q^{(d-1)m(m+1)/2}\f{(Q;Q)_M}{(Q;Q)_m^{d-1}}\l(2H_m^{(2)}(Q)+\f{n^2-1}{12}\r)\pmod{\Phi_n(q)}.
\end{align*}
Combining this with Lemmas \ref{th1sumQ} and \ref{th1sumQ-rewrite} gives, modulo $\Phi_n(q)^3$,
\begin{align*}
&\sum_{k=0}^{n-1}(Q^k+q^{(d-1)(n^2-1)/2})\f{(Q/q;Q)_k^d}{(Q;Q)_k^d}\\
&\qquad\eq (-1)^{M}Q^{(d-1)m(m+1)/2}\f{(Q;Q)_M}{(Q;Q)_m^{d-1}}\l(2-d(d-1)(1-q^n)^2\l(H_m^{(2)}(Q)+\f{n^2-1}{24}\r)\r),
\end{align*}
as desired.

The proof of Theorem \ref{mainth1} is now complete.\qed

\section{Proof of Theorem \ref{mainth2}}\label{sec3}

The following lemma plays a key role in the proof of Theorem \ref{mainth2}.

\begin{lemma}\label{zeta_to_cyclotomic}
Let $n$ and $s$ be positive integers, and let $F(q)=P(q)/S(q)$,
where $P(q),S(q)\in\mathbb Q[q]$ and $\gcd(S(q),\Phi_n(q))=1$. Then
\[
 F(q)\equiv0\pmod{\Phi_n(q)^s}
\]
if and only if, for every primitive $n$-th root of unity $\zeta$,
\[
 F(\zeta \e^{-x})=O(x^s).
\]
\end{lemma}

\begin{proof}
Since $S(q)$ is relatively prime to $\Phi_n$, the stated congruence is
equivalent to $\Phi_n(q)^s\mid P(q)$. We may assume that $P$ is
not identically zero, as the result is immediate otherwise.

Fix a primitive $n$-th root of unity $\zeta$ and write
$P(q)=(q-\zeta)^r H(q)$, where $r\ge0$ and $H(\zeta)\ne0$.
Since $S(\zeta)\ne0$ and $\zeta \e^{-x}-\zeta=-\zeta x+O(x^2)$, we have
\[
 F(\zeta \e^{-x})
 =(\zeta \e^{-x}-\zeta)^r
   \frac{H(\zeta \e^{-x})}{S(\zeta \e^{-x})}
 =(-\zeta)^r\frac{H(\zeta)}{S(\zeta)}x^r+O(x^{r+1}).
\]
The coefficient of $x^r$ is nonzero. Thus the first nonzero term
has degree exactly $r$, so $F(\zeta \e^{-x})=O(x^s)$ if and only if
$r\ge s$, or equivalently, if and only if $(q-\zeta)^s$ divides $P(q)$.

The factors $(q-\zeta)^s$ corresponding to distinct primitive $n$-th
roots of unity are pairwise coprime. Hence they all divide $P(q)$
if and only if their product divides $P(q)$. This product is
$\Phi_n(q)^s$, which proves the lemma.
\end{proof}

We now reduce the difference of the left-hand sides of \eqref{mainth2eq} and \eqref{mainth1eq}.

\begin{lemma}\label{left-hand-diff}
Under the assumptions of Theorem \ref{mainth1}, the left-hand side of \eqref{mainth2eq} minus that of \eqref{mainth1eq} is congruent modulo
$\Phi_n(q)^3$ to
\begin{equation}\label{left-hand-diff-eq}
\sum_{k=0}^M\big(Q^k+q^{(d-1)(n^2-1)/2}\big)
 \frac{(Q/q;Q)_k^d}{(Q;Q)_k^d}
 \left\{\left(
 \frac{[n]_q(Q;Q)_{n-1-k}(Q;Q)_k}
 {q^k(qQ;Q)_{n-1-k}(Q/q;Q)_k}
 \right)^d-1\right\}.
\end{equation}
\end{lemma}

\begin{proof}
By the same argument as in \eqref{eq:first-tail}, we have 
\begin{align}\label{truncate1.8}
 &\sum_{k=0}^{n-1}\big(Q^k+q^{(d-1)(n^2-1)/2}\big)
          \frac{(Q/q;Q)_k^d}{(Q;Q)_k^d}\notag\\
 &\qquad\equiv\sum_{k=0}^{M}\big(Q^k+q^{(d-1)(n^2-1)/2}\big)
          \frac{(Q/q;Q)_k^d}{(Q;Q)_k^d}
               \pmod{\Phi_n(q)^3}.
\end{align}
Now we truncate the sum in \eqref{mainth2eq}. For $0\le k<m$, $(qQ;Q)_k$ is coprime to $\Phi_n(q)$. Since
$[n]_q=(1-q^n)/(1-q)$ is divisible by $\Phi_n(q)$ and $d\ge3$, for $0\le k<m$ we have
\[
 \left(\frac{[n]_q(Q;Q)_k}{(qQ;Q)_k}\right)^d
 \equiv0\pmod{\Phi_n(q)^3}.
\]
For $k\ge m$, the denominator contains $1-q^{dm+1}=1-q^n$,
which cancels with the same factor in $[n]_q$. Hence we have
\begin{align}\label{truncate1.12}
 & [n]_q^d\sum_{k=0}^{n-1}
 \left(1+q^{(d-1)(n^2-1)/2-d(n-1)}Q^k\right)
 \frac{(Q;Q)_k^d}{(qQ;Q)_k^d}\notag\\
 &\qquad\equiv \sum_{k=m}^{n-1}
 \left(1+q^{(d-1)(n^2-1)/2-d(n-1)}Q^k\right)
 \left(\frac{[n]_q(Q;Q)_k}{(qQ;Q)_k}\right)^d\notag\\
 &\qquad=\sum_{k=0}^{M}
 \left(1+q^{(d-1)(n^2-1)/2-d(n-1)}Q^{n-1-k}\right)
 \left(\frac{[n]_q(Q;Q)_{n-1-k}}{(qQ;Q)_{n-1-k}}\right)^d\pmod{\Phi_n(q)^3}.
\end{align}
In the last equality of \eqref{truncate1.12}, the weight simplifies as follows:
$$
 1+q^{(d-1)(n^2-1)/2-d(n-1)}Q^{n-1-k}=1+q^{(d-1)(n^2-1)/2}Q^{-k}=Q^{-k}\big(Q^k+q^{(d-1)(n^2-1)/2}\big).
$$
Moving $Q^{-k}=(q^{-k})^d$ inside the $d$-th power gives the following
expression for the last sum in \eqref{truncate1.12}:
\[
 \sum_{k=0}^M\big(Q^k+q^{(d-1)(n^2-1)/2}\big)
 \left(\frac{[n]_q(Q;Q)_{n-1-k}}{q^k(qQ;Q)_{n-1-k}}\right)^d .
\]

Subtracting \eqref{truncate1.8} from \eqref{truncate1.12}, we find that
the left-hand side of \eqref{mainth2eq} minus that of \eqref{mainth1eq} is congruent modulo
$\Phi_n(q)^3$ to
\begin{align}\label{difference}
 &\sum_{k=0}^M\big(Q^k+q^{(d-1)(n^2-1)/2}\big)
 \left\{\left(\frac{[n]_q(Q;Q)_{n-1-k}}{q^k(qQ;Q)_{n-1-k}}\right)^d
       -\left(\frac{(Q/q;Q)_k}{(Q;Q)_k}\right)^d\right\}\notag\\
 &\qquad=\sum_{k=0}^M\big(Q^k+q^{(d-1)(n^2-1)/2}\big)
 \frac{(Q/q;Q)_k^d}{(Q;Q)_k^d}
 \left\{\left(
 \frac{[n]_q(Q;Q)_{n-1-k}(Q;Q)_k}
 {q^k(qQ;Q)_{n-1-k}(Q/q;Q)_k}
 \right)^d-1\right\},
\end{align}
as desired.
\end{proof}

Fix a primitive $n$-th root $\zeta$ and substitute $q=\zeta \e^{-x},\ Q=q^d=\zeta^d \e^{-dx}$. Denote the right-hand side of \eqref{difference} by 
$$
h(x):=\sum_{k=0}^Mu_k(x)v_k(x),
$$ 
where
$$
u_k(x):=\big(Q^k+q^{(d-1)(n^2-1)/2}\big)
 \frac{(Q/q;Q)_k^d}{(Q;Q)_k^d}
$$
and
$$
v_k(x):=\left(
 \frac{[n]_q(Q;Q)_{n-1-k}(Q;Q)_k}
 {q^k(qQ;Q)_{n-1-k}(Q/q;Q)_k}
 \right)^d-1.
$$
We now derive the Taylor expansion of $h(x)$ at $x=0$.

\begin{lemma}\label{h(0)+h'(0)}
We have $h(0)=h'(0)=0$.
\end{lemma}

\begin{proof}
{\rm(i)} We first prove $h(0)=0$. Note that the quotient in the $d$-th power in $v_k(x)$ admits the factorization
\begin{equation}\label{prod}
\frac{[n]_q(Q;Q)_{n-1}}{(qQ;Q)_{n-1}}
\prod_{i=1}^k
\frac{(1-q^{di-1-dn})(1-q^{di})}
{(1-q^{di-dn})(1-q^{di-1})}.
\end{equation}
When $x=0$, each factor in the product equals $1$, since
$\zeta^{dn}=1$. For the factor in front of the product, cancellation
of $1-q^n$ gives
\begin{equation}\label{prod1}
\frac{[n]_q(Q;Q)_{n-1}}{(qQ;Q)_{n-1}}
=
\frac{\prod_{i=1}^{n-1}(1-q^{di})}
     {\prod_{\substack{0\le i<n\\i\ne m}}(1-q^{di+1})}.    
\end{equation}
The exponents in the numerator run through all nonzero residue classes
modulo $n$. The denominator exponents do likewise: the omitted index
$i=m$ is precisely the one for which $di+1=n$. Hence the numerator
and denominator have the same value at $x=0$. 

Combining the above, we find that the quotient in the $d$-th power equals $1$, which implies that $v_k(0)=0$, and so $h(0)=0$.

{\rm(ii)} We now show $h'(0)=0$. In view of {\rm(i)}, we have
$$
h'(0)=\sum_{k=0}^M\l\{u_k(x)
\f{\d}{\d x}\left(
 \frac{[n]_q(Q;Q)_{n-1-k}(Q;Q)_k}
 {q^k(qQ;Q)_{n-1-k}(Q/q;Q)_k}
 \right)^d\r\}\bigg|_{x=0}.
$$
Observe that 
$$
\f{\d(1-q^t)}{\d x}=\f{\d(1-\zeta^t\e^{-tx})}{\d x}=t\zeta^t\e^{-tx}=tq^t.
$$
By \eqref{prod} and \eqref{prod1}, we obtain
\begin{align*}
&\l\{\f{\d}{\d x}\left(
 \frac{[n]_q(Q;Q)_{n-1-k}(Q;Q)_k}
 {q^k(qQ;Q)_{n-1-k}(Q/q;Q)_k}
 \right)^d\r\}\Bigg/\left(
 \frac{[n]_q(Q;Q)_{n-1-k}(Q;Q)_k}
 {q^k(qQ;Q)_{n-1-k}(Q/q;Q)_k}
 \right)^d\\
 &\qquad=d\Bigg(\sum_{i=1}^{n-1}\f{diq^{di}}{1-q^{di}}-\sum_{\substack{0\leq i<n\\ i\neq m}}\f{(di+1)q^{di+1}}{1-q^{di+1}}+\sum_{i=1}^k\f{(di-1-dn)q^{di-1-dn}}{1-q^{di-1-dn}}\\
 &\qquad\quad+\sum_{i=1}^k\f{diq^{di}}{1-q^{di}}-\sum_{i=1}^k\f{(di-dn)q^{di-dn}}{1-q^{di-dn}}-\sum_{i=1}^k\f{(di-1)q^{di-1}}{1-q^{di-1}}\Bigg).
\end{align*}
At $x=0$ we have
\begin{align*}
\sum_{\substack{0\leq i<n\\ i\neq m}}\f{(di+1)q^{di+1}}{1-q^{di+1}}&=\sum_{i=0}^{m-1}\f{(di+1)q^{di+1}}{1-q^{di+1}}+\sum_{i=m+1}^{n-1}\f{(di+1)q^{di+1}}{1-q^{di+1}}\\
&=\sum_{i=1}^m\f{(d(m-i)+1)q^{d(m-i)+1}}{1-q^{d(m-i)+1}}+\sum_{i=1}^{M}\f{(d(m+i)+1)q^{d(m+i)+1}}{1-q^{d(m+i)+1}}\\
&=\sum_{i=1}^m\f{(n-di)q^{-di}}{1-q^{-di}}+\sum_{i=m+1}^{n-1}\f{(dn+n-di)q^{-di}}{1-q^{-di}}\\
&=-\sum_{i=1}^{n-1}(n-di)\f{1}{1-q^{di}}-dn\sum_{i=m+1}^{n-1}\f{1}{1-q^{di}},
\end{align*}
and
$$
\sum_{i=1}^{k}\f{q^{di-1}}{1-q^{di-1}}=\sum_{i=1}^{k}\f{q^{di-1
+n}}{1-q^{di-1+n}}=\sum_{i=m+1}^{m+k}\f{q^{di}}{1-q^{di}}.
$$
Therefore, with the help of Lemma \ref{harmonicsym}, we have
\begin{equation*}
\f{\d}{\d x}\left(
 \frac{[n]_q(Q;Q)_{n-1-k}(Q;Q)_k}
 {q^k(qQ;Q)_{n-1-k}(Q/q;Q)_k}
 \right)^d\bigg|_{x=0}=-d^2n\l(\sum_{i=k+1}^{k+m}\f{1}{1-Q^i}-\f{m}{2}\r).
\end{equation*}
Combining this with \eqref{reverse-prod-eq}, we have
\begin{equation}\label{h'(0)key}
h'(0)=-d^2n\sum_{k=0}^{M}Q^k\frac{(Q/q;Q)_k^d}{(Q;Q)_k^d}\l(\sum_{i=k+1}^{k+m}\f{1}{1-Q^i}+\sum_{i=M-k+1}^{n-1-k}\f{1}{1-Q^i}-m\r).
\end{equation}
Meanwhile,
\begin{align}\label{h'(0)key1}
\sum_{i=k+1}^{k+m}\f{1}{1-Q^i}+\sum_{i=M-k+1}^{n-1-k}\f{1}{1-Q^i}&=\sum_{i=k+1}^{k+m}\f{1}{1-Q^i}-\sum_{i=k+1}^{k+m}\f{Q^i}{1-Q^{i}}=m.
\end{align}
Substituting \eqref{h'(0)key1} into \eqref{h'(0)key}, we immediately obtain $h'(0)=0$.
\end{proof}

\begin{lemma}\label{h''(0)}
At $q=\zeta$ and $Q=\zeta^d$, we have
\begin{equation}\label{hsecond-value}
 h''(0)=2n^2(-1)^M Q^{(d-1)m(m+1)/2}
 \frac{(Q;Q)_M}{(Q;Q)_m^{d-1}}
 \left(\frac{d^2(n-1)^2}{4}-\frac{d(n^2-1)}{12}\right).
\end{equation}
\end{lemma}

\begin{proof}
In the expressions evaluated at $x=0$ below, we understand
$q=\zeta$ and $Q=\zeta^d$.

In light of the proof of Lemma \ref{h(0)+h'(0)}, we have
\begin{align}
h''(0)&=\sum_{k=0}^M(u_k''(0)v_k(0)+2u_k'(0)v_k'(0)+u_k(0)v_k''(0))\notag\\
&=-2d^2n\sum_{k=0}^Mu_k'(0)\l(\sum_{i=k+1}^{k+m}\f{1}{1-Q^i}-\f{m}{2}\r)+\sum_{k=0}^Mu_k(0)v_k''(0).
\end{align}

At $x=0$, 
$$
\sum_{i=M-k+1}^{M-k+m}\f{1}{1-Q^i}-\f{m}{2}=-\sum_{i=k+1}^{k+m}\f{Q^i}{1-Q^i}-\f{m}{2}=-\sum_{i=k+1}^{k+m}\f{1}{1-Q^i}+\f{m}{2}.
$$
Since $di-1\eq di+n-1=d(m+i)\pmod{n}$, via a similar argument as before we obtain
\begin{align*}
u_k'(0)&=\l(-dkQ^k-\f{(d-1)(n^2-1)}{2}q^{(d-1)(n^2-1)/2}\r) \frac{(Q/q;Q)_k^d}{(Q;Q)_k^d}\\
&\quad+d\l(Q^k+q^{(d-1)(n^2-1)/2}\r)\frac{(Q/q;Q)_k^d}{(Q;Q)_k^d}\l(\sum_{i=m+1}^{m+k}\f{(di-n)Q^{i}}{1-Q^{i}}-\sum_{i=1}^k\f{diQ^{i}}{1-Q^{i}}\r).
\end{align*}
Differentiating $u_{M-k}(x)$ directly and then using \eqref{reverse-prod-eq} at $x=0$, we get
\begin{align*}
u_{M-k}'(0)&=\l(-d(M-k)q^{(d-1)(n^2-1)/2}-\f{(d-1)(n^2-1)}{2}Q^k\r) \frac{(Q/q;Q)_k^d}{(Q;Q)_k^d}\\
&\quad+d\l(Q^k+q^{(d-1)(n^2-1)/2}\r)\frac{(Q/q;Q)_k^d}{(Q;Q)_k^d}\l(\sum_{i=m+1}^{n-1-k}\f{(di-n)Q^{i}}{1-Q^{i}}-\sum_{i=1}^{M-k}\f{diQ^{i}}{1-Q^{i}}\r).
\end{align*}
Combining these, we arrive at
\begin{align}\label{h''(0)key1}
&2\sum_{k=0}^Mu_k'(0)\l(\sum_{i=k+1}^{k+m}\f{1}{1-Q^i}-\f{m}{2}\r)\notag\\
&\qquad=\sum_{k=0}^Mu_k'(0)\l(\sum_{i=k+1}^{k+m}\f{1}{1-Q^i}-\f{m}{2}\r)+\sum_{k=0}^Mu_{M-k}'(0)\l(\sum_{i=M-k+1}^{M-k+m}\f{1}{1-Q^i}-\f{m}{2}\r)\notag\\
&\qquad=\sum_{k=0}^M(u_k'(0)-u_{M-k}'(0))\l(\sum_{i=k+1}^{k+m}\f{1}{1-Q^i}-\f{m}{2}\r)
\end{align}
Noting that
\begin{align*}
&\sum_{i=m+1}^{m+k}\frac{(di-n)Q^i}{1-Q^i}
 -\sum_{i=1}^k\frac{diQ^i}{1-Q^i}
 -\sum_{i=m+1}^{n-1-k}\frac{(di-n)Q^i}{1-Q^i}
 +\sum_{i=1}^{M-k}\frac{diQ^i}{1-Q^i}\\
&\qquad=(d-1)n\left(\sum_{i=k+1}^{k+m}\frac1{1-Q^i}-\frac m2\right)
       +k-\frac M2,
\end{align*}
we have
\begin{align}\label{uprime-pair}
u_k'(0)-u_{M-k}'(0)
&=\frac{(d-1)n(n-1)}2
 \left(Q^k-q^{(d-1)(n^2-1)/2}\right)
 \frac{(Q/q;Q)_k^d}{(Q;Q)_k^d}\notag\\
&\quad+d(d-1)n \left(Q^k+q^{(d-1)(n^2-1)/2}\right)
 \frac{(Q/q;Q)_k^d}{(Q;Q)_k^d}
 \left(\sum_{i=k+1}^{k+m}\frac1{1-Q^i}-\frac m2\right).
\end{align}
Taking the first derivative with respect to $x$ and the mixed derivative with respect to $x$ and $y$ of \eqref{subszeta'}, respectively, evaluating at $(x,y)=(0,0)$, and then replacing $\zeta$ by $Q$, we obtain
\begin{gather}
\label{first-block-sum}
\sum_{k=0}^M Q^k\frac{(Q/q;Q)_k^d}{(Q;Q)_k^d}
 \sum_{i=k+1}^{k+m}\frac1{1-Q^i}=0,\\
\label{square-block-sum}
\sum_{k=0}^M Q^k\frac{(Q/q;Q)_k^d}{(Q;Q)_k^d}
 \left(\sum_{i=k+1}^{k+m}\frac1{1-Q^i}\right)^2=0.
\end{gather}
Here we have used $Q^{-M}=Q/q$ at $x=0$.
Substituting \eqref{uprime-pair} into \eqref{h''(0)key1},
and applying \eqref{reverse-prod-eq} and \eqref{h'(0)key1}, gives
\begin{align}\label{mixed-derivative-zero}
&2\sum_{k=0}^M u_k'(0)
 \left(\sum_{i=k+1}^{k+m}\frac1{1-Q^i}-\frac m2\right)\notag\\*
&\quad=2d(d-1)n\sum_{k=0}^M Q^k\frac{(Q/q;Q)_k^d}{(Q;Q)_k^d}
 \left\{\left(\sum_{i=k+1}^{k+m}\frac1{1-Q^i}\right)^2
       -\frac m2\sum_{i=k+1}^{k+m}\frac1{1-Q^i}\right\}=0,
\end{align}
where the last equality follows from \eqref{first-block-sum}
and \eqref{square-block-sum}.

We now calculate $\sum_{k=0}^Mu_k(0)v_k''(0)$. By \eqref{prod} and \eqref{prod1}, we have
\begin{align*}
 v_k'(x)
 &=d(1+v_k(x))\Bigg\{
 \sum_{i=1}^{n-1}\frac{diq^{di}}{1-q^{di}}
 -\sum_{\substack{0\le i<n\\i\ne m}}
     \frac{(di+1)q^{di+1}}{1-q^{di+1}}+\sum_{i=1}^k
     \frac{(di-1-dn)q^{di-1-dn}}{1-q^{di-1-dn}}\\
 &\quad+\sum_{i=1}^k\frac{diq^{di}}{1-q^{di}}-\sum_{i=1}^k
     \frac{(di-dn)q^{di-dn}}{1-q^{di-dn}}
 -\sum_{i=1}^k\frac{(di-1)q^{di-1}}{1-q^{di-1}}\Bigg\},
\end{align*}
where $q=\zeta\e^{-x}$. Note that
\[
 \frac{\d}{\d x}\frac{tq^t}{1-q^t}
 =\frac{-t^2q^t(1-q^t)-t^2q^{2t}}{(1-q^t)^2}
 =-\frac{t^2q^t}{(1-q^t)^2}.
\]
Differentiating the displayed formula for $v_k'(x)$ once more, and using $v_k(0)=0$ and
\[
 v_k'(0)=-d^2n\left(\sum_{i=k+1}^{k+m}\frac1{1-Q^i}-\frac m2\right),
\]
we obtain
\begin{align*}
 v_k''(0)
 &=-d^2n v_k'(0)
       \left(\sum_{i=k+1}^{k+m}\frac1{1-Q^i}-\frac m2\right)+d\sum_{i=1}^m\frac{(n^2-2dni)Q^i}{(1-Q^i)^2}+d\sum_{i=1}^k
       \frac{(d^2n^2-2d^2ni)Q^i}{(1-Q^i)^2}\\
 &\quad+d\sum_{i=m+1}^{n-1}
       \frac{((d+1)^2n^2-2d(d+1)ni)Q^i}{(1-Q^i)^2}
 +d\sum_{i=m+1}^{m+k}
       \frac{(2d^2ni-d(d+2)n^2)Q^i}{(1-Q^i)^2}\\
 &=d^4n^2\left(\sum_{i=k+1}^{k+m}\frac1{1-Q^i}-\frac m2\right)^2
       +d(d+1)n^2H_{n-1}^{(2)}(Q)-2d^2n^2H_k^{(2)}(Q)\\
&\quad-d^2(d+2)n^2
       \left(H_{m+k}^{(2)}(Q)-H_k^{(2)}(Q)\right)+2d^3n\sum_{i=k+1}^{k+m}\frac{iQ^i}{(1-Q^i)^2}.
\end{align*}
Moreover, replacing $i$ by $n-i$, we find that
\begin{gather*}
 H_{M-k}^{(2)}(Q)
 =H_{n-1}^{(2)}(Q)-H_{m+k}^{(2)}(Q),\\
 H_{m+M-k}^{(2)}(Q)-H_{M-k}^{(2)}(Q)
 =H_{m+k}^{(2)}(Q)-H_k^{(2)}(Q),\\
 \sum_{i=k+1}^{k+m}\frac{iQ^i}{(1-Q^i)^2}
 +\sum_{i=M-k+1}^{n-1-k}\frac{iQ^i}{(1-Q^i)^2}
 =n\left(H_{m+k}^{(2)}(Q)-H_k^{(2)}(Q)\right).
\end{gather*}
Combining these identities with \eqref{h'(0)key1}, we conclude that
\begin{align}\label{vsecond-pair}
 v_k''(0)+v_{M-k}''(0)
 =2dn^2\left\{H_{n-1}^{(2)}(Q)
       -d\left(H_{m+k}^{(2)}(Q)-H_k^{(2)}(Q)\right)\right\}+2d^4n^2
       \left(\sum_{i=k+1}^{k+m}\frac1{1-Q^i}-\frac m2\right)^2.
\end{align}

Combining \eqref{mixed-derivative-zero}, \eqref{vsecond-pair}
and \eqref{reverse-prod-eq}, we finally obtain
\begin{align*}
 h''(0)
 &=\sum_{k=0}^M u_k(0)v_k''(0)=\sum_{k=0}^M Q^k\frac{(Q/q;Q)_k^d}{(Q;Q)_k^d}
       \left(v_k''(0)+v_{M-k}''(0)\right)\\
 &=2dn^2\sum_{k=0}^M Q^k\frac{(Q/q;Q)_k^d}{(Q;Q)_k^d}
   \Bigg\{H_{n-1}^{(2)}(Q)
       -d\left(H_{m+k}^{(2)}(Q)-H_k^{(2)}(Q)\right)+d^3
       \left(\sum_{i=k+1}^{k+m}\frac1{1-Q^i}-\frac m2\right)^2\Bigg\}\\
 &=2dn^2(-1)^M Q^{(d-1)m(m+1)/2}
       \frac{(Q;Q)_M}{(Q;Q)_m^{d-1}}
       \left(H_{n-1}^{(2)}(Q)+\frac{d^3m^2}{4}\right)\\
 &=2n^2(-1)^M Q^{(d-1)m(m+1)/2}
       \frac{(Q;Q)_M}{(Q;Q)_m^{d-1}}
       \left(\frac{d^2(n-1)^2}{4}-\frac{d(n^2-1)}{12}\right),
\end{align*}
where we have used \eqref{first-block-sum}, \eqref{square-block-sum},
Lemmas \ref{harmonicsym} and \ref{sumharmonic1}.

This completes the proof.
\end{proof}

\medskip
\noindent{\it Proof of Theorem \ref{mainth2}}.
Subtracting the right-hand side of \eqref{mainth1eq} from that of \eqref{mainth2eq} gives
\begin{align}\label{goal}
(-1)^M Q^{(d-1)m(m+1)/2}\frac{(Q;Q)_M}{(Q;Q)_m^{d-1}}
(1-q^n)^2\left(\frac{d^2(n-1)^2}{4}-\frac{d(n^2-1)}{12}\right).
\end{align}
By Theorem \ref{mainth1} and Lemma \ref{left-hand-diff}, it suffices to show that \eqref{left-hand-diff-eq} is congruent to \eqref{goal} modulo $\Phi_n(q)^3$.

Write \eqref{goal} as $A(q)(1-q^n)^2$, and let $F(q)$ be the sum in
\eqref{left-hand-diff-eq} minus \eqref{goal}. Fix a primitive $n$-th root of unity $\zeta$.
Since $\gcd(d,n)=1$, the factors $1-q^{di}$ with $1\le i<n$
are nonzero at $q=\zeta$. In particular, the denominator of $A(q)$ does not vanish at $q=\zeta$.
In \eqref{left-hand-diff-eq}, the factor $1-q^n$ in $(qQ;Q)_{n-1-k}$ cancels with the
numerator of $[n]_q$ for every $0\le k\le M$. The remaining factors
of $(qQ;Q)_{n-1-k}$ and all factors of $(Q/q;Q)_k$ are nonzero
at $q=\zeta$, since the unique solutions of $di+1\equiv0$ and
$di-1\equiv0\pmod n$ in $1\le i<n$ are $m$ and $M+1$, respectively.
Thus the reduced denominator of $F(q)$ is relatively prime to $\Phi_n(q)$.

Put $q=\zeta \e^{-x}$. The sum in \eqref{left-hand-diff-eq} becomes $h(x)$.
By Lemma \eqref{h(0)+h'(0)}, $h(0)=h'(0)=0$, while Lemma \ref{h''(0)} gives
$h''(0)=2n^2 A(\zeta)$. Taylor's formula therefore yields
\[
 h(x)=\frac{h''(0)}{2}x^2+O(x^3)
     =n^2 A(\zeta)x^2+O(x^3).
\]
On the other hand, $A(\zeta \e^{-x})=A(\zeta)+O(x)$ and $\zeta^n=1$.
Consequently, \eqref{goal} has the expansion
\begin{align*}
 A(\zeta \e^{-x})(1-\e^{-nx})^2
 &=\bigl(A(\zeta)+O(x)\bigr)\bigl(n^2x^2+O(x^3)\bigr)\\
 &=n^2 A(\zeta)x^2+O(x^3).
\end{align*}
Subtracting these expansions gives $F(\zeta \e^{-x})=O(x^3)$.
Since $\zeta$ was arbitrary, Lemma \ref{zeta_to_cyclotomic} with $s=3$
gives $F(q)\equiv0\pmod{\Phi_n(q)^3}$. This proves Theorem \ref{mainth2}.\qed

\begin{Acks}
This work is supported by the National Natural Science Foundation of China (grant nos. 12201301, 12371004), and the Postgraduate Research \& Practice Innovation Program of Jiangsu Province (grant no. 26CXJH2214).
\end{Acks}

\end{document}